\documentclass[11pt,a4paper]{article}
\usepackage[T1]{fontenc}
\usepackage[utf8]{inputenc}
\usepackage{lmodern}
\usepackage[margin=24mm]{geometry}
\usepackage{amssymb,mathtools,amsthm,booktabs,microtype,tikz}
\usepackage[hidelinks]{hyperref}
\hypersetup{
  pdftitle={A sharp quantitative Craig theorem in Wasserstein distance},
  pdfauthor={Jan Vecer},
  pdfsubject={Gaussian quadratic forms and Wasserstein independence}
}
\numberwithin{equation}{section}
\newtheorem{theorem}{Theorem}[section]
\newtheorem{mainresult}{Theorem}

\newtheorem{lemma}[theorem]{Lemma}
\newtheorem{proposition}[theorem]{Proposition}
\newtheorem{corollary}[theorem]{Corollary}
\theoremstyle{definition}

\theoremstyle{definition}
\newtheorem{remark}[theorem]{Remark}
\newcommand{\E}{\mathbb E}
\newcommand{\Prob}{\mathbb P}
\newcommand{\R}{\mathbb R}
\newcommand{\Law}{\mathcal L}
\newcommand{\Cov}{\operatorname{Cov}}
\newcommand{\Var}{\operatorname{Var}}

\newcommand{\tr}{\operatorname{tr}}

\title{A sharp quantitative Craig theorem in Wasserstein distance}
\author{Jan Vecer\\[3pt]
  \small Department of Probability and Mathematical Statistics\\
  \small Faculty of Mathematics and Physics, Charles University\\
  \small Sokolovská 83, 186 75 Prague 8, Czech Republic\\
  \small\href{mailto:Jan.Vecer@mff.cuni.cz}{\texttt{Jan.Vecer@mff.cuni.cz}}}
\date{}
\makeatletter
\renewcommand{\maketitle}{%
  \begin{center}
    {\LARGE \@title\par}\medskip
    {\large\begin{tabular}{c}\@author\end{tabular}\par}
  \end{center}}
\makeatother

\begin{document}
\maketitle

\begin{abstract}
Craig's theorem states that $X^\top AX$ and $X^\top BX$, for standard Gaussian $X$ and symmetric $A,B$, are independent exactly when $AB=0$. Let $F,G$ be the centred forms of variance one and put $\varepsilon=\|AB\|_{\rm HS}+|\tr(AB)|$. The quadratic Wasserstein distance $W_2$ from their joint law to the product of their marginals satisfies $c\varepsilon^2\le W_2\le C\varepsilon^{3/4}$ uniformly in dimension. Equivalently, $c'\Delta\le W_2\le C'\Delta^{3/8}$ for $\Delta=\Cov(F^2,G^2)$. Both powers are sharp. We give sharp rates in every finite Wasserstein order and for orthogonal sums of squares under covariance perturbations. For scalar multiple Wiener integrals of fixed orders, the optimal exponent exceeds $1/4$. It tends to $1/4$ as the smaller order grows and to $5/16$ when one order is two and the other grows. The square-root bound holds uniformly exactly when one order is one.
\end{abstract}

\begin{quote}\small
\end{quote}

\section{Introduction}

For standard Gaussian $X$ and symmetric $A,B$, Craig~\cite{Craig43} and Sakamoto~\cite{Sakamoto44,Sakamoto44b} independently proposed that $X^\top AX$ and $X^\top BX$ are independent exactly when $AB=0$. Cochran~\cite{Cochran34} encountered the question in the analysis of variance. Ogawa and Olkin~\cite{OgawaOlkin08} credit Matusita~\cite{Matusita49} with the first correct proof of necessity. When $AB$ is small, how large or small can the distance to independence be?

Üstünel and Zakai~\cite{UZ} replaced $AB$ by the first kernel contraction for multiple Wiener integrals $F,G$. Rosiński and Samorodnitsky~\cite{RS} gave the equivalent condition $\Delta=\Cov(F^2,G^2)=0$.\\

\noindent\emph{Distance and defect.}
For laws with finite $s$th moments, $1\le s<\infty$, the Wasserstein distance of order $s$ is $W_s(\mu,\nu)=\inf (\E|Z-Z'|^s)^{1/s}$ over couplings $Z\sim\mu$, $Z'\sim\nu$, using the Euclidean norm. Write $W_s$ for $W_s(\Law(F,G),\Law(F)\otimes\Law(G))$. For standardised (centred, unit-variance) forms put $\varepsilon=\varepsilon(A,B)=\|AB\|_{\rm HS}+|\tr(AB)|$. The Hilbert--Schmidt norm $\|T\|_{\rm HS}=(\sum_{i,j}|T_{ij}|^2)^{1/2}$ uses all entries, and the operator norm $\|T\|_{\rm op}=\sup_{|v|=1}|Tv|$ is the greatest stretch of a unit vector. For $A=B=I_n/\sqrt{2n}$ we have $\|AB\|_{\rm HS}\to0$, yet projection onto $(x-y)/\sqrt2$ gives $W_2\ge1$.

Bourguin, Tudor and Zurcher~\cite{BTZ} recently proved $W_2\le C\Delta^{1/4}$ by Gaussian interpolation. The exponent is sharp for vectors when the pairwise defects are summed. For quadratic forms this gives $W_2\le C\varepsilon^{1/2}$. Section~\ref{sec:interpolation} uses the same interpolation. Theorem~\ref{thm:classification} and Corollary~\ref{thm:dichotomy} also settle their two questions about scalar pairs.\\

\noindent\emph{Contributions.}
\begin{list}{\textup{(\roman{enumi})}}{\usecounter{enumi}\setlength{\leftmargin}{2.2em}\setlength{\labelwidth}{1.8em}\setlength{\itemsep}{1pt}\setlength{\parsep}{0pt}\setlength{\topsep}{1pt}}
\item Theorem~\ref{thm:quadratic-uniform} gives $c\varepsilon^2\le W_2\le C\varepsilon^{3/4}$ with dimension-independent constants. Correlated squares attain the lower bound. Two forms sharing a third square attain the upper rates in every $W_s$.
\item For standardised orthogonal sums of squares with Gaussian error covariance $I+K$, Proposition~\ref{prop:anova} gives the sharp bound $W_2\le C\delta^2$ for $\delta=\|K\|_{\rm op}\le1/2$.
\item For fixed scalar orders Theorem~\ref{thm:classification} gives a power above $1/4$ in $W_2$. The square-root bound holds uniformly exactly when one order is one, and otherwise fails even in $W_1$ (Corollary~\ref{thm:dichotomy}).
\end{list}

\subsection{Main results}\label{sec:main-results}
Write $a\lesssim b$, or $b\gtrsim a$, if $a\le Cb$ with $C$ depending only on the indicated parameters. Write $a\asymp b$ if $a\lesssim b$ and $b\lesssim a$, and set $\log_+ x=\max\{0,\log x\}$ for $x>0$.

\begin{mainresult}[A quantitative Craig theorem]\label{thm:quadratic-uniform}
Let $X$ be standard Gaussian in $\R^n$. For real symmetric matrices $A,B$, suppose $F=X^\top AX-\tr A$ and $G=X^\top BX-\tr B$ have variance one. Then $4\varepsilon^2\le\Delta\le48\varepsilon^2$, and the following bounds hold with constants independent of $n,A,B$.
\begin{list}{\textup{(\roman{enumi})}}{\usecounter{enumi}\setlength{\leftmargin}{2.2em}\setlength{\labelwidth}{1.8em}\setlength{\itemsep}{2pt}\setlength{\topsep}{3pt}}
\item In quadratic Wasserstein distance,
\[
  c\,\varepsilon^2\le W_2\le C\,\varepsilon^{3/4},
  \qquad\text{or equivalently}\qquad
  c'\Delta\le W_2\le C'\Delta^{3/8}.
\]
\item For $1<s<\infty$, $W_s\le C_s\Delta^{(s+1)/(4s)}$. At $s=1$, the bound is $W_1\le C\sqrt\Delta[1+\log_+(1/\Delta)]$, interpreted as zero at $\Delta=0$.
\item Both sides of \textup{(i)} are sharp. For independent standard normals $X_1,X_2$, put $Y_r=rX_1+\sqrt{1-r^2}\,X_2$. The standardised squares of $X_1,Y_r$ satisfy $W_2\asymp\Delta$ as $r\downarrow0$. With a third independent standard normal $X_3$, standardising $(X_1^2+tX_3^2,X_2^2+tX_3^2)$ attains all the upper rates in \textup{(i)} and \textup{(ii)} as $t\downarrow0$.
\end{list}
The assertions also hold for unit-variance double Wiener integrals with self-adjoint Hilbert--Schmidt kernels $A,B$.
\end{mainresult}

\paragraph*{Two cases with a square-root bound}
If $\min(\|A\|_{\mathrm{op}},\|B\|_{\mathrm{op}})\le 1/(5\sqrt s)$, then $W_s\le C_s\sqrt\Delta$. If $n=2$, then $W_2\le2\sqrt\Delta$ without a restriction on the eigenvalues. Both estimates are proved in Section~\ref{sec:quadratic-uniform}.

\begin{figure}[htbp]
\centering
\begin{tikzpicture}[x=1cm,y=1cm,>=stealth,font=\small,
                    every node/.style={inner sep=1.3pt}]
\begin{scope}
  \node[anchor=west,font=\small\bfseries] at (-.24,2.52) {Sharpness example};
  \fill[black!14] (0,0) rectangle (1.22,1.22);
  \draw[dashed] (0,1.73)--(1.73,1.73)--(1.73,0);
  \draw[thick] (0,1.22)--(1.22,1.22)--(1.22,0);
  \draw[->] (0,0)--(4.92,0) node[above left] {$x$};
  \draw[->] (0,0)--(0,2.20) node[right] {$y$};
  \draw (1.22,0)--++(0,-.07) node[below] {$t$};
  \draw (0,1.22)--++(-.07,0) node[left] {$t$};
  \node[align=center] at (.59,.77) {excess\\$\asymp t$};
  \draw[->,semithick] (1.06,.36)--(2.42,.36);
  \node[anchor=west] at (2.44,.36) {distance $\gtrsim t$};
  \node[anchor=west] at (1.79,1.73) {enlarged square};
  \node[anchor=west] at (-.24,-.64) {$W_2^2\gtrsim t\cdot t^2,\quad \Delta\asymp t^4$};
\end{scope}
\begin{scope}[xshift=6.75cm]
  \node[anchor=west,font=\small\bfseries] at (-.24,2.52) {Uniform upper bound};
  \fill[black!14] (0,0)--(1.75,0)--(0,1.75)--cycle;
  \draw[thick] (0,1.75)--(1.75,0);
  \draw[->] (0,0)--(4.92,0) node[above left] {$x$};
  \draw[->] (0,0)--(0,2.20) node[right] {$y$};
  \draw (1.75,0)--++(0,-.07) node[below] {$2h$};
  \draw (0,1.75)--++(-.07,0) node[left] {$2h$};
  \node at (.57,.53) {$O(h^3)$};
  \node[align=left,anchor=west] at (1.91,1.45) {Interpolation cost\\$O(\Delta/h)$};
  \node[anchor=west] at (-.24,-.64) {$W_2^2\lesssim h^3+\Delta/h,\quad h=\Delta^{1/4}$};
\end{scope}
\end{tikzpicture}
\caption{In uncentred coordinates (left), the joint mass in the shaded square exceeds the product mass in the larger dashed square by order $t$. For the upper bound (right), the product density of the two independent squares is modified only on the shaded triangle before interpolation.}
\label{fig:corner}
\end{figure}
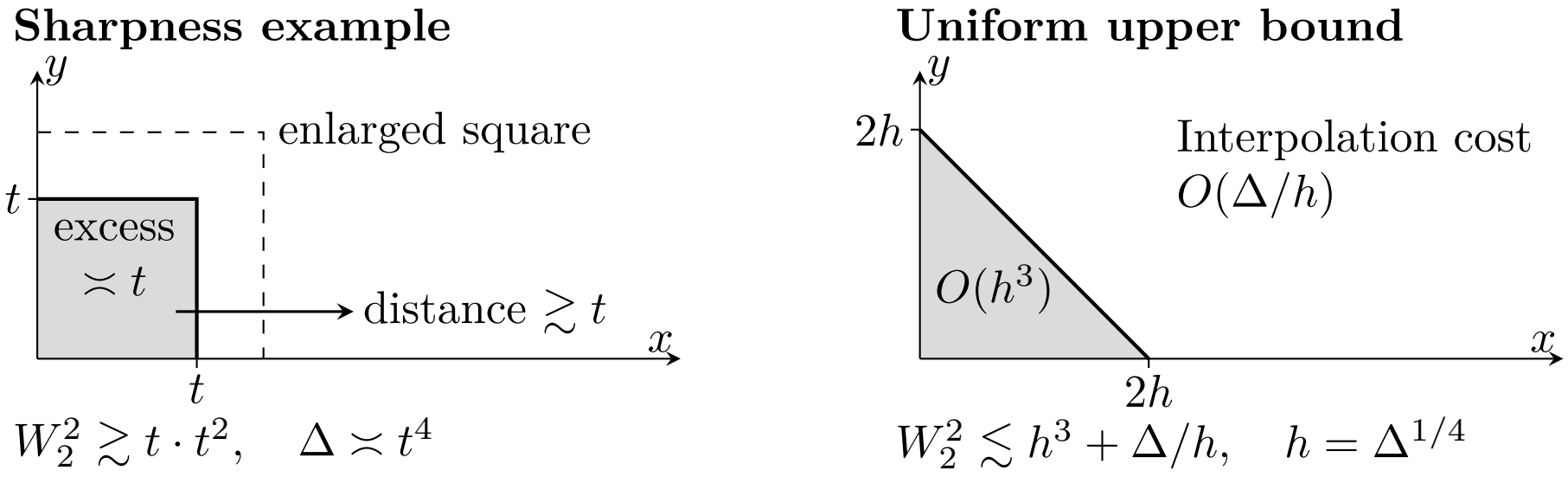

\paragraph*{Proof outline for Theorem~\ref{thm:quadratic-uniform}}
Section~\ref{sec:rank} derives the exact formula for $\Delta$ and uses the test $x^2y^2$ to recover the known estimate $\Delta\le CW_2$. Together they give $c\varepsilon^2\le W_2$. The rank-one case of Proposition~\ref{prop:anova} proves sharpness for correlated squares. Figure~\ref{fig:corner} shows where the exponent $3/8$ comes from. On the left, in the uncentred coordinates of Proposition~\ref{prop:three-gaussians}, the common square $tX_3^2$ puts enough extra mass in $[0,t]^2$ to force mass of order $t$ beyond a larger square, a distance of order $t$. This costs at least order $t^3$ in squared transport, and $\Delta\asymp t^4$.

For the upper bound, Section~\ref{sec:quadratic-uniform} applies Proposition~\ref{prop:higher-nondeg} if the eigenvalues of either matrix are all small. Otherwise it separates two independent Gaussian squares, one in each coordinate, at cost $O(\sqrt\Delta)$ in $W_2$. The right panel shows the triangle $x+y<2h$, where the proof modifies their product density. At scale $h$ this modification costs $O(h^3)$ in squared transport and Gaussian interpolation costs $O(\Delta/h)$. Balancing the two at $h=\Delta^{1/4}$ gives $W_2^2=O(\Delta^{3/4})$.

Let $\mathbb W$ be an isonormal Gaussian process on a real separable Hilbert space $\mathfrak H$, so $\E[\mathbb W(h)\mathbb W(k)]=\langle h,k\rangle$. We write $I_p(f)$ for the multiple Wiener integral of order $p$ with symmetric kernel $f\in\mathfrak H^{\odot p}$, normalised by $\E I_p(f)^2=p!\|f\|^2$. These integrals form the $p$th Wiener chaos. The tensor $f\otimes_r g$ is obtained by taking inner products in $r$ kernel coordinates, or equivalently by summing $r$ common indices in an orthonormal basis. In the quadratic case the kernels are $A,B$ and the two contractions are $AB$ and $\tr(AB)$.

For unit-variance multiple Wiener integrals $F=I_p(f)$, $G=I_q(g)$, let $\eta_{p,q}$ be the supremum of the powers $\eta$ for which $W_2\le C_{p,q,\eta}\Delta^\eta$ holds for every such pair with $0<\Delta\le1$. Theorem~\ref{thm:quadratic-uniform} gives $\eta_{2,2}=3/8$.

\noindent\begin{minipage}{\linewidth}
\begin{mainresult}[Exponents by chaos order]\label{thm:classification}
Put $m=\min(p,q)$ and $a_d=\min\{1/2,2/d\}$ for $d\ge2$. The exponents $\eta_{p,q}$ satisfy the bounds in Table~\ref{tab:orders}. For $m=1$ the estimate $W_2\le\sqrt\Delta$ holds. For every choice of orders, $\eta_{p,q}>1/4$. For $p,q\ge2$,
\[
 \frac{1}{32m}\le \eta_{p,q}-\frac14\le\frac{1}{2m}.
\]
In particular $\eta_{p,q}\to1/4$ as $m\to\infty$, whereas $\lim_{q\to\infty}\eta_{2,q}=5/16$.
\end{mainresult}
\end{minipage}\par

\begin{center}
\refstepcounter{table}\label{tab:orders}{\small\upshape\textbf{Table~\thetable.} Quadratic Wasserstein exponents}\par\smallskip
\renewcommand{\arraystretch}{1.45}
\begin{tabular}{@{}ll@{}}
\toprule
\textup{Chaos orders} & \textup{Exponent in quadratic Wasserstein distance}\\
\midrule
$m=1$ & $\eta_{p,q}=1/2$ \\
$(2,2)$ & $\eta_{2,2}=3/8$ \\
\addlinespace[5pt]
$(2,q)$, $q\ge3$ & $\dfrac5{16}<\eta_{2,q}\le\dfrac5{16}+\dfrac{a_q}{8}$ \\
\addlinespace[7pt]
$p,q\ge3$ & $\dfrac14+\dfrac1{32m}\le\eta_{p,q}\le\dfrac14+\dfrac{a_p+a_q}{8}$\\
\bottomrule
\end{tabular}
\end{center}

\paragraph*{Proof outline for Theorem~\ref{thm:classification}}
For one first-chaos coordinate, Proposition~\ref{prop:first} resamples its Gaussian direction and gives $W_2\le\sqrt\Delta$. The example following its proof shows that the exponent $1/2$ is sharp. For higher orders, Theorem~\ref{thm:higher-cutoff} integrates by parts where one gradient is large and uses the inequality of Carbery and Wright~\cite{CarberyWright01} to bound the probability that it is small. With one quadratic coordinate, separating a Gaussian square independent of the other coordinate gives the exponent $5/16$ in Theorem~\ref{thm:one-quadratic}. Corollary~\ref{cor:one-quadratic-refined} improves it strictly for each fixed $q\ge3$.

The upper bounds on $\eta_{p,q}$ come from examples in Section~\ref{sec:orders}. Near a nondegenerate minimum of a Hermite polynomial of degree two through four, an interval of length $u$ captures probability of order $u^{1/2}$. For degrees $d\ge5$, an interval at zero for $\operatorname{Re}\big((X+iY)^d\big)$ captures probability of order $u^{2/d}$ for independent standard Gaussians $X,Y$. These are the exponents $a_d$ in Corollary~\ref{cor:mixed-ceiling}. They yield the two limits in Theorem~\ref{thm:classification}. A different perturbation of two Hermite minima gives the failure of the square-root bound in $W_1$ (Proposition~\ref{prop:moving} and Corollary~\ref{thm:dichotomy}).

\subsection{Related work and organisation}\label{sec:related}
Driscoll and Gundberg~\cite{DriscollGundberg86} survey the early proofs of Craig's theorem. Ogawa and Olkin~\cite{OgawaOlkin08} trace its development in Japan and the United States. Bobkov, Chistyakov and Götze~\cite{BCG16} study the analogous stability question for Cramér's characterisation of the normal law. Mordant and Segers~\cite{MS} and Nies, Staudt and Munk~\cite{NSM} use transport from a joint distribution to the product of its marginals to measure dependence. Wiesel~\cite{Wiesel22} compares conditional and marginal laws.

Kallenberg~\cite{Kallenberg91} gave a Hermite-polynomial proof that vanishing of the first contraction suffices for independence. Nourdin and Rosiński~\cite{NR} studied asymptotic moment independence. Nourdin, Nualart and Peccati~\cite{NNP} proved strong asymptotic independence and quantitative comparisons for smooth product tests. Tudor~\cite{Tudor25} used Stein's method for quantitative asymptotic independence with a prescribed Gaussian target. For a standard Gaussian coordinate $F=\mathbb W(h)$, Pimentel~\cite{Pimentel} and Tudor~\cite{Tudor25} obtained first-order bounds involving the directional derivative of $G$. Proposition~\ref{prop:first} gives an explicit estimate in every finite Wasserstein order.

\paragraph*{Organisation}
Section~\ref{sec:rank} computes the matrix defect and gives the examples attaining the two bounds in Theorem~\ref{thm:quadratic-uniform}. Section~\ref{sec:interpolation} develops the Gaussian interpolation estimates and proves the upper bounds on distance. Section~\ref{sec:orders} constructs the examples at fixed orders and completes the proof of Theorem~\ref{thm:classification}.

\subsection{Notation for the proofs}\label{sec:notation}
We use $H_d$ for the probabilists' Hermite polynomial and $D,\delta$ for the Malliavin derivative and its adjoint, the Gaussian divergence, as in Nualart~\cite{Nualart}.
A Gaussian variable is \emph{private} to one coordinate if it is independent of all Gaussian variables used by the other. A term formed from such variables is a private part. For example, $X_1^2$ and $X_2^2$ are the private squares in $(X_1^2+tX_3^2,X_2^2+tX_3^2)$ for independent standard Gaussians $X_1,X_2,X_3$.

We use the following form of the dynamic transport bound of Ambrosio, Gigli and Savaré~\cite[Theorem~8.3.1]{AGS}. Let $\mu_\tau$ be a narrowly continuous curve of probability measures with finite $s$th moments. If a Borel velocity $v_\tau$ satisfies $\partial_\tau\mu_\tau+\operatorname{div}(v_\tau\mu_\tau)=0$ in distributions and its $L^s(\mu_\tau)$ norm is integrable in time, then
\begin{equation}\label{eq:transport-speed}
 W_s(\mu_0,\mu_T)\le\int_0^T\|v_\tau\|_{L^s(\mu_\tau)}\,d\tau .
\end{equation}
For $s=1$ the same conclusion follows by integrating Lipschitz tests along the curve and applying Kantorovich--Rubinstein duality.

\section{The matrix defect and sharpness of the bounds}\label{sec:rank}
For symmetric $A,B$ and a standard Gaussian vector $X$, let $F=X^\top AX-\tr A$ and $G=X^\top BX-\tr B$. Without a normalisation assumption,
\begin{equation}\label{eq:matrix-defect}
 \Delta=\Cov(F^2,G^2)
 =32\|AB\|_{\rm HS}^2+16\tr((AB)^2)+8(\tr(AB))^2.
\end{equation}
Indeed, the term of degree four in the joint cumulant generating function is $2\tr((uA+vB)^4)$ by the classical Gaussian trace formula of Lancaster~\cite{Lancaster}. Four of the six words containing two copies of each matrix have trace $\tr(A^2B^2)=\|AB\|_{\rm HS}^2$ and the other two have trace $\tr((AB)^2)$. Differentiating twice in each variable and adding $2\Cov(F,G)^2=8(\tr(AB))^2$ gives \eqref{eq:matrix-defect}. Since $|\tr((AB)^2)|\le\|AB\|_{\rm HS}^2$, the defect lies between $16\|AB\|_{\rm HS}^2+8(\tr AB)^2$ and $48\|AB\|_{\rm HS}^2+8(\tr AB)^2$. In particular $4\varepsilon(A,B)^2\le\Delta\le48\varepsilon(A,B)^2$. The identity extends to self-adjoint Hilbert--Schmidt kernels by finite-rank projection and $L^4$ convergence of the centred quadratic forms. At $\Delta=0$ it recovers the matrix criterion for independence. Nabeya~\cite{Nabeya01} gives the corresponding characterisation for double Wiener integrals.

\paragraph*{The lower bound in Theorem~\ref{thm:quadratic-uniform}}
The estimate $\Delta\le C_{p,q}W_2$ holds for normalised pairs of any fixed orders~\cite[Remark~6.1]{BTZ}. For quadratic forms, take any coupling of $(F,G)$ with a pair $(F',G')$ having the product law, and let $D_0=|(F,G)-(F',G')|$. Then
\[
 \Delta=\E[(FG-F'G')(FG+F'G')],\qquad
 |FG-F'G'|\le (|F|+|G'|)D_0 .
\]
By Hölder's inequality and hypercontractivity, the $L^2$ norm of $(|F|+|G'|)(|FG|+|F'G'|)$ is bounded by an absolute constant, since all four variables have uniformly bounded sixth moments. Cauchy--Schwarz and the infimum over couplings give $\Delta\le C W_2$. Proposition~\ref{prop:three-gaussians} attains the upper rates in Theorem~\ref{thm:quadratic-uniform}. The rank-one example in Proposition~\ref{prop:anova} attains the lower bound.

\begin{proposition}[Three Gaussian variables]\label{prop:three-gaussians}
Let $X_1,X_2,X_3$ be independent standard Gaussian variables, $S=X_3^2$, and $d_t=\sqrt{2(1+t^2)}$. The two centred, unit-variance second-chaos variables
\[
 F_t=\frac{X_1^2-1+t(S-1)}{d_t},\qquad
 G_t=\frac{X_2^2-1+t(S-1)}{d_t}
\]
have $\Delta_t=14t^4/(1+t^2)^2$. As $t\downarrow0$, the distance from their joint law to the product of their marginals satisfies
\[
 W_s^s\gtrsim_s t^{s+1}\quad(1<s<\infty),\qquad
 W_1\gtrsim t^2\log(1/t).
\]
\end{proposition}
\begin{proof}
The unnormalised matrices are $\operatorname{diag}(1,0,t)$ and $\operatorname{diag}(0,1,t)$. Their product has a single nonzero entry $t^2$, so \eqref{eq:matrix-defect} gives $56t^4/d_t^4$ after normalisation. For the transport lower bounds work with $P_t=\Law(X_1^2+tS,X_2^2+tS)$ and its product-marginal law $Q_t$. The common affine standardisation divides the distance by $d_t$.

Write $\Phi_2(z)=\Prob(X_1^2\le z)$, extended by zero to $z<0$. For fixed $z$, $t^{-1/2}\Phi_2(tz)\to\sqrt{2/\pi}\sqrt{z_+}$ and $\Phi_2(tz)\le\sqrt{2t/\pi}\sqrt{z_+}$. For each $b>0$, conditioning on $S$ and using dominated convergence gives
\[
 t^{-1}P_t([0,bt]^2)\longrightarrow\tfrac2\pi\E(b-S)_+,\qquad
 t^{-1}Q_t([0,bt]^2)\longrightarrow\tfrac2\pi\big(\E\sqrt{(b-S)_+}\big)^2 .
\]
At $b=1$ the first limit exceeds the second by $(2/\pi)\Var(\sqrt{(1-S)_+})>0$. By continuity there are $c,\alpha>0$ with $P_t([0,t]^2)-Q_t([0,(1+\alpha)t]^2)\ge ct$ for small $t$. Every coupling therefore moves mass at least $ct$ by distance at least $\alpha t$. This gives the first assertion.

For the logarithm take the $1$-Lipschitz test $\phi(x,y)=\min(x,y)$. Integration of the joint survival function and conditional independence give the exact identity
\[
 \int\phi\,d(P_t-Q_t)=\int_0^\infty\Var\!\big(\Phi_2(r-tS)\big)\,dr.
\]
Let $S'$ be an independent copy of $S$. On the event $S\in[0,1]$, $S'\in[2,3]$, of fixed positive probability, the arguments $r-tS'$ and $r-tS$ lie in $[r/2,r]$ for $6t\le r\le1$ and differ by at least $t$. The Gaussian-square density there is at least $c/\sqrt r$, so the independent-copy formula for the variance gives $\Var(\Phi_2(r-tS))\ge c't^2/r$. Integration from $6t$ to $1$ and Lipschitz duality give the second assertion.
\end{proof}

\begin{proposition}[Sums of squares with correlated errors]\label{prop:anova}
Let $M,N$ be nonzero orthogonal projections with $MN=0$. Suppose that $Y\sim N(0,\Sigma)$, where $\Sigma=I+K$, $K$ is symmetric and $\delta=\|K\|_{\rm op}\le1/2$. Centre each of $Y^\top MY$ and $Y^\top NY$ and divide by its own standard deviation. For the resulting pair,
\[
 W_2\le C \delta^2 .
\]
The constant is absolute and the power is sharp even for two rank-one projections.

\end{proposition}
\begin{proof}
Put $\Sigma_M=M\Sigma M$ and $\Sigma_N=N\Sigma N$, restricted to the respective ranges. The standard Gaussian vectors $U=\Sigma_M^{-1/2}MY$ and $V=\Sigma_N^{-1/2}NY$ have cross-covariance $R=\Sigma_M^{-1/2}(M\Sigma N)\Sigma_N^{-1/2}$. Since $M\Sigma N=MKN$ and $\Sigma\ge(1-\delta)I$, we have $r=\|R\|_{\rm op}\le \delta/(1-\delta)\le2\delta$. We keep $U$, and hence the first sum of squares, fixed in the coupling. The second standardised sum is $q_{B_*}(V)=V^\top B_* V-\tr B_*$, where $B_*=\Sigma_N/(\sqrt2\|\Sigma_N\|_{\rm HS})$.

First consider a standard normal $Z_0$. The distance in $W_2$ between $(Z_0+a)^2-a^2$ and $Z_0^2$ is at most $Ca^2$. For $|a|\ge1$, the same $Z_0$ gives cost norm $2|a|$. For $|a|\le1$, interpolate by $T_t=(Z_0+ta)^2-t^2a^2$, $0\le t\le1$. The dot denotes differentiation in $t$ with $Z_0$ fixed, so $\dot T_t=2aZ_0$. Given $T_t$, the magnitude $x=|Z_0+ta|$ is determined, and the two Gaussian densities at $x$ and $-x$ give $\E[\dot T_t\mid T_t]=2a(x\tanh(tax)-ta)$. Its $L^2$ norm is at most $Ct a^2$, since $|\tanh u|\le|u|$ and $\E x^4$ is uniformly bounded. Differentiating a smooth test along $T_t$ gives the continuity equation with this velocity. Integrating by \eqref{eq:transport-speed} on the line proves the claim.

Write $V=\mu+L_R Z$, where $\mu=R^\top U$, $L_R=(I-R^\top R)^{1/2}$ and $Z$ is a standard Gaussian vector independent of $U$. In an eigenbasis of $B_*$ with eigenvalues $b_i$, put $T=\sum_i b_i((Z_i+\mu_i)^2-\mu_i^2-1)$. The difference $q_{B_*}(V)-T$ is the sum of two centred quadratic forms with kernels $L_R B_* L_R-B_*$ in $Z$ and $R B_* R^\top$ in $U$, and the bilinear form $2\mu^\top B_*(L_R-I)Z$. As $\|L_R-I\|_{\rm op}\le r^2$, $\|L_R\|_{\rm op}\le1$ and $r\le1$, the Gaussian second-moment formulas bound its $L^2$ norm by $Cr^2\|B_*\|_{\rm HS}$.

Given $U$, transport each $(Z_i+\mu_i)^2-\mu_i^2$ to a standard Gaussian square by the increasing quantile map. These maps are measurable in $\mu_i$ by the Gaussian distribution formula. The target coordinates are independent with the same product law for every $U$. The coordinate errors are conditionally independent and have mean zero, so the mean squared cost for their weighted sum is at most $C\sum_i b_i^2\E\mu_i^4\le 3Cr^4\|B_*\|_{\rm HS}^2$. The centred target sum has the law of $q_{B_*}(V)$ and is independent of the first sum. Since $\|B_*\|_{\rm HS}=1/\sqrt2$ and $r\le2\delta$, the triangle inequality proves the bound.

For sharpness, take the two coordinate projections in $\R^2$ and let $\Sigma$ have diagonal entries one and off-diagonal entries $r$, where $0<r\le1/2$. Here $\delta=r$. Write $u=(1,0)^\top$, $v=(r,\sqrt{1-r^2})^\top$. For a standard Gaussian vector $X$, the standardised squares of $u^\top X$ and $v^\top X$ have kernels $A=uu^\top/\sqrt2$ and $B=vv^\top/\sqrt2$. Hence
\[
 \varepsilon=(r+r^2)/2,\qquad \Delta=8r^2+6r^4
\]
by \eqref{eq:matrix-defect}. Their covariance is $r^2$. Under any coupling with a pair $(F',G')$ having the product law, Cauchy--Schwarz gives
\[
 r^2=\E[(F-F')G+F'(G-G')]
 \le \sqrt2\,\bigl(\E|(F,G)-(F',G')|^2\bigr)^{1/2}.
\]
Thus $r^2/\sqrt2\le W_2\le Cr^2$. This proves sharpness here and attains the lower bound in Theorem~\ref{thm:quadratic-uniform}.
\end{proof}

For comparison, $M\Sigma N=MKN$ gives $\varepsilon\le 3\delta+2\delta^2\le4\delta$ for the standardised forms. Theorem~\ref{thm:quadratic-uniform} alone therefore gives $O(\delta^{3/4})$, which orthogonality improves to $O(\delta^2)$.

\begin{remark}[Attainment of the linear rate at general orders]\label{par:linear-sharpness}
For all positive chaos orders $p,q$ with $\max(p,q)\ge2$, there are unit-variance pairs satisfying $W_s\asymp_{p,q,s}\Delta$ for every $1\le s<\infty$. By symmetry take $q\ge2$. Let $X,Y$ be independent standard Gaussians. Let $\xi$ and $\zeta$ be products of $p-1$ and $q-1$ further independent standard Gaussians, all independent of $X,Y$ and of each other, with an empty product equal to one. The pair
\[
 F=\xi X,\qquad G_r=\zeta\bigl(rX+\sqrt{1-r^2}\,Y\bigr)
\]
has unit variances and belongs to the stated chaoses. The marginal laws do not depend on $r$. The Gaussian fourth-moment formula gives $\Delta_r=2r^2$. We show $W_s\asymp_{p,q,s} r^2$ for every $1\le s<\infty$.

The bounded Lipschitz test $\cos x\cos y$, integrated against the joint law minus the product of the marginals, gives
\[
 \E\!\left[e^{-(\xi^2+\zeta^2)/2}\{\cosh(r\xi\zeta)-1\}\right]
 \ge \tfrac12 r^2 \E[\xi^2e^{-\xi^2/2}]\,\E[\zeta^2e^{-\zeta^2/2}] .
\]
Both factors are positive, so $W_1\gtrsim_{p,q}r^2$. For the upper bound introduce an independent symmetric sign $\sigma$ and put $V_u=\sigma uX+\sqrt{1-u^2}Y$. By symmetry of $\zeta$ and $Y$, $(\xi X,\zeta V_r)$ has the law of $(F,G_r)$. For $\lambda_u=\Law(X,V_u)$ the conditional velocity in its second coordinate is
\[
 b_u(x,v)=\E[\partial_u V_u\mid X=x,V_u=v]
       =\frac{x\tanh(uxv/(1-u^2))-uv}{1-u^2}.
\]
Indeed, conditional on $X=x$, the two normal densities of $V_u$ give posterior mean $\tanh(uxv/(1-u^2))$ for $\sigma$. Hence $|b_u(x,v)|\le Cu(1+x^2)|v|$ for $0\le u\le1/2$. The marginals are standard normal, so $\|b_u\|_{L^s(\lambda_u)}\le C_s u$. Differentiating a smooth test along $(X,V_u)$ gives the continuity equation with velocity $(0,b_u)$, and \eqref{eq:transport-speed} yields $W_s(\lambda_r,\lambda_0)\le C_s r^2$. At $u=0$ the two coordinates are independent. Multiplying both endpoints of a coupling by the same independent pair $(\xi,\zeta)$ increases its $L^s$ cost norm by at most $\|\max(|\xi|,|\zeta|)\|_s$. This proves the matching upper bound for every stated pair of orders.
\end{remark}

\section{Gaussian interpolation and Wasserstein upper bounds}\label{sec:interpolation}

\subsection{The interpolation coefficient}
Take independent copies $Y,U$ of the isonormal process $\mathbb W$ on $\mathfrak H$. Put $a_\rho=\sqrt{1-\rho^2}$ and $X_\rho=\rho Y+a_\rho U$. For $F=I_p(f)$ and $G=I_q(g)$ set
\[
 Z_\rho=(F(X_\rho),G(Y)),\qquad
 w=(DF)(X_\rho),\qquad \Gamma=\|w\|_{\mathfrak H}^2,\qquad C_\rho=\langle w,(DG)(Y)\rangle_{\mathfrak H} .
\]
Here $DF$ acts on the input of $F$, and $D_U,\delta_U$ denote differentiation and Gaussian divergence in the copy $U$. The endpoints $Z_0,Z_1$ have respectively the product and joint laws.

\begin{lemma}\label{lem:higher-interp}
For $\varphi\in C_b^2(\R^2)$ and $0<\rho<1$,
\[
 \frac{d}{d\rho}\E\varphi(Z_\rho)=\E[C_\rho\,\partial_{12}\varphi(Z_\rho)] .
\]
For $2\le k<\infty$, uniformly in $\rho$,
\[
 \|C_\rho\|_k+\big\|\|D_U C_\rho\|_{\mathfrak H}\big\|_k
 \le C_{p,q,k}\left(\sum_{r=1}^{p\wedge q}\|f\otimes_r g\|^2\right)^{1/2}
 \le C'_{p,q,k}\sqrt\Delta .
\]
\end{lemma}
\begin{proof}
In finite rank the cross-covariance matrix of $(X_\rho,Y)$ is $\rho I$. Apply Price's formula in the form of Voigtlaender~\cite{Voigtlaender} to $(x,y)\mapsto\varphi(F(x),G(y))$. The chain rule gives
\[
 \sum_i\partial_{x_i y_i}\bigl[\varphi(F(x),G(y))\bigr]
 = \partial_{12}\varphi(F(x),G(y))\,\langle \nabla F(x),\nabla G(y)\rangle ,
\]
which proves the differentiation identity.

To bound the coefficient, use the isometries $J_\rho h=(\rho h,a_\rho h)$ and $Kh=(h,0)$ into $\mathfrak H\oplus\mathfrak H$ indexed by $(Y,U)$. In finite rank, write the two derivatives in an orthonormal basis and apply the product formula. For $r=1,\ldots,p\wedge q$, the term in chaos $p+q-2r$ has kernel
\[
 pq(r-1)!\binom{p-1}{r-1}\binom{q-1}{r-1}\rho^{r-1}
 \,\operatorname{Sym}\!\left[(J_\rho^{\otimes(p-r)}\otimes K^{\otimes(q-r)})(f\otimes_r g)\right].
\]
One contracted index is the derivative index summed in $C_\rho$. The other $r-1$ come from the product formula, each with a factor $\rho$ because $J_\rho^*K=\rho I$. Orthogonality, the Wiener isometry and the contraction property of symmetrisation give the $L^2$ bound. Finite-rank approximation of $f,g$ gives the same expansion and bound in general. To pass the differentiation identity to the limit, first integrate it over a compact subinterval of $(0,1)$. The approximating integrals and gradients converge in $L^4$ by fixed-chaos hypercontractivity, so the coefficients converge in $L^2$ with uniformly bounded norms. Boundedness and continuity of $\partial_{12}\varphi$ give convergence under the integral. The limiting integrand is continuous in $\rho$ by the same kernel isometries, so differentiation recovers the asserted identity. The Gaussian derivative identity for a finite sum of chaoses gives $\E\|D_U C_\rho\|^2\le(p+q-2)\E C_\rho^2$. Hypercontractivity yields the $L^k$ bounds, componentwise followed by Minkowski for the Hilbert-valued derivative. Finally, Nourdin and Rosiński~\cite[(3.5)--(3.6)]{NR} give $\Delta\ge p!q!\sum_{r=1}^{p\wedge q}\binom p r\binom q r\|f\otimes_r g\|^2$.
\end{proof}

\begin{proposition}[A coordinate with inverse gradient moments]\label{prop:higher-nondeg}
Let $F,G$ have unit variance and $1\le s<\infty$. If $\E\|DF\|^{-8s}\le K$, then
\[
 W_s\le C_{p,q,s}(1+K)^{1/(4s)}\sqrt\Delta .
\]
\end{proposition}
\begin{proof}
Write $V=w/\Gamma$ and $\mathcal H_F=(D^2F)(X_\rho)$. In the $U$ variables, $D_U w=a_\rho \mathcal H_F$ and
\[
 \delta_U V=(\delta_U w)/\Gamma+
 2a_\rho\langle w,\mathcal H_F w\rangle/\Gamma^2 .
\]
Uniformly in $\rho$, $\E\|w\|^2=p$ and $\E\|\mathcal H_F\|_{\rm HS}^2=p(p-1)$. The divergence of $w$ in $U$ lies in chaos $p$, with $\E|\delta_U w|^2\le\E\|w\|^2+\E\|D_Uw\|_{\rm HS}^2\le p^2$ by the Gaussian divergence isometry. Thus $\|\mathcal H_F\|_{\rm HS}$ and $\delta_U w$ have bounded moments of each fixed order. The displayed divergence is bounded in absolute value by $(|\delta_U w|+2\|\mathcal H_F\|_{\rm HS})/\Gamma$. Hölder's inequality and Lemma~\ref{lem:higher-interp} in
$\delta_U(C_\rho V)=C_\rho\delta_U V-\langle D_U C_\rho,V\rangle$
give $\|\delta_U(C_\rho V)\|_s\le C_{p,q,s}(1+K)^{1/(4s)}\sqrt\Delta$.

To justify the integration by parts, first replace $V$ by $V_\lambda=w/(\Gamma+\lambda)$. For fixed $\lambda>0$, smooth cylindrical approximation gives the product and divergence formulas. In the two terms for $\delta_U V_\lambda$, the denominators are $\Gamma+\lambda$ and $(\Gamma+\lambda)^2$. The preceding bounds therefore give integrable majorants independent of $\lambda$. Since $D_U F(X_\rho)=a_\rho w$ and $D_U G(Y)=0$, letting $\lambda\downarrow0$ gives
\[
 \frac{d}{d\rho}\E\varphi(Z_\rho)
 =a_\rho^{-1}\E[\partial_2\varphi(Z_\rho)\,\delta_U(C_\rho V)] .
\]
With $\rho=\sin\tau$, the conditional expectation of $\delta_U(C_\rho V)$ given $Z_\rho$ is the second component of a velocity field whose first component is zero. Its $L^s$ norm has the bound above. Integrating this bound over $0\le\tau\le\pi/2$ in \eqref{eq:transport-speed} gives the assertion. The interpolated endpoints are continuous in $W_s$ by the kernel isometry and hypercontractivity.
\end{proof}

\subsection{Quadratic forms and the proof of Theorem~\ref{thm:quadratic-uniform}}\label{sec:quadratic-uniform}
Work first in a finite-dimensional standard Gaussian space. For real
symmetric matrices $A,B$, write $q_A(x)=x^\top Ax-\tr A$ and
$\varepsilon=\|AB\|_{\rm HS}+|\tr(AB)|$. Identity~\eqref{eq:matrix-defect} gives $\varepsilon\asymp\sqrt{\Cov(q_A^2,q_B^2)}$, where both
forms are evaluated at the same Gaussian vector. All constants
below are uniform in the dimension. If $\varepsilon=0$, then $AB=0$ and Craig's theorem gives independence. In what follows take $\varepsilon>0$ and fix $1\le s<\infty$.

For arbitrary symmetric $A,B$, Lemma~\ref{lem:higher-interp} reads
\begin{equation}\label{eq:quad-price}
 \frac{d}{d\rho}\E\phi(q_A(X_\rho),q_B(Y))
 =\E[C_\rho\,\partial_{12}\phi(q_A(X_\rho),q_B(Y))],
 \qquad C_\rho=4X_\rho^\top ABY .
\end{equation}
The first kernel contraction has norm $\|AB\|_{\rm HS}$, and the second
is $\tr(AB)$. Hence for any fixed $k\ge2$,
\begin{equation}\label{eq:quad-mixed-weight}
 \sup_{\rho}\big(\|C_\rho\|_k+\|\,|D_U C_\rho|\,\|_k\big)\le C_k \varepsilon .
\end{equation}

\paragraph*{A quadratic form with small eigenvalues}
Now $\|A\|_{\rm HS}=\|B\|_{\rm HS}=1/\sqrt2$ by the variance
normalisation. Set $c_s=1/(5\sqrt s)$, so $1/(4c_s^2)=25s/4>4s$.
If $\|A\|_{\rm op}\le c_s$, concavity of
$v\mapsto\log(1+2\lambda v)$ gives, for the eigenvalues $a_i$ of $A$,
\[
 \E e^{-\lambda|AX|^2}
 =\prod_i(1+2\lambda a_i^2)^{-1/2}
 \le(1+2\lambda c_s^2)^{-\|A\|_{\rm HS}^2/(2c_s^2)} .
\]
Integrating against $\lambda^{4s-1}d\lambda/\Gamma(4s)$ gives
$\E|AX|^{-8s}\le C_s$. Since $D q_A=2AX$,
Proposition~\ref{prop:higher-nondeg} gives $W_s\le C_s\sqrt\Delta$.
The same reasoning applies to $B$ by symmetry. The Laplace estimate
also holds for Hilbert--Schmidt kernels by taking limits in the
Gaussian product, so the same cutoff applies in infinite rank.

\paragraph*{Two independent private squares}
Suppose the forms can be written as
\[
 F=a(X_0^2-1)+F_0,\qquad G=b(Y_0^2-1)+G_0,
\]
where $X_0,Y_0$ are standard Gaussian and $X_0,Y_0,(F_0,G_0)$ are independent. Reflecting or translating either coordinate preserves $W_s$, so we may take $a,b>0$ and omit the centring constants in the two squares. Assume $c_s/2\le a,b\le1$. The product density of $aX_0^2$ and $bY_0^2$ on the positive quadrant is
\[
 k_0(x,y)=\frac{e^{-x/(2a)-y/(2b)}}{2\pi\sqrt{abxy}}.
\]
The density of $R=x+y$ under $k_0$ is bounded above and below on $0<R<2$ by positive constants depending only on $s$, by the substitution $x=Rz$, $y=R(1-z)$.
For $0<h\le1/2$, put
\[
 k_h(x,y)=k_0(x,y)q_h(R),\quad
 q_h(r)=\min\{1,(r/h)^{s+1}\}+c_h\psi(r/h).
\]
Here $\psi$ is a fixed nonnegative smooth function supported in $(1,2)$
with positive integral, and $c_h$ is chosen so that $\int k_h=1$.
The removed mass and $\int\psi(R/h)k_0$ have order $h$, so $0<c_h\le C$.
The two laws agree on $R\ge2h$. Coupling their common part identically
and their residual parts inside the triangle $R<2h$ gives
\begin{equation}\label{eq:quad-taper-cost}
 W_s(k_0,k_h)^s\le C_s h^{s+1}.
\end{equation}
On the quadrant put $\theta=y/R$ and extend $k_h$ and the following
current by zero outside it.
\[
 J_h=\big(\partial_y(\theta k_h),\,
          \partial_x((1-\theta)k_h)\big).
\]
These derivatives are locally integrable functions. On each vertical
line $x>0$, $\theta k_h$ tends to zero at $y=0$ like $\sqrt y$. The second component has the analogous trace on $x=0$. There is
therefore no boundary measure in either component. In distributions,
$\operatorname{div}J_h=\partial_{12}k_h$. Since
$|q_h'(r)|/q_h(r)\le C/r$ almost everywhere, differentiation and
$\theta/y=(1-\theta)/x=1/R$ give $|J_h|\le C k_h(1+R^{-1})$.
Consequently
\begin{equation}\label{eq:quad-taper-energy}
 \int\frac{|J_h|^s}{k_h^{s-1}}\le C_s\int(1+R^{-s})k_h
 \le C_s K_s(h),\qquad K_s(h)=
 \begin{cases}1+\log(1/h),&s=1,\\h^{1-s},&s>1.\end{cases}
\end{equation}
For $R<h$ use $q_h(R)=(R/h)^{s+1}$, and for $h<R<1$ integrate $r^{-s}$.
All constants are uniform in $a,b\in[c_s/2,1]$.

Take any residual symmetric matrices $A_0,B_0$ and let
$L_\rho=(q_{A_0}(X_\rho),q_{B_0}(Y))$, independent of the private
pair. Set $\varepsilon_0=\|A_0B_0\|_{\rm HS}+|\tr(A_0B_0)|$.
The law with density $p_\rho(z)=\E k_h(z-L_\rho)$ joins the two
regularised endpoints. Applying \eqref{eq:quad-price} to translated
tests and using $\operatorname{div}J_h=\partial_{12}k_h$ yields the
continuity equation with current
$j_\rho(z)=-\E[C_\rho J_h(z-L_\rho)]$, where $C_\rho$ is now formed
using $A_0,B_0$. Conditional Jensen's inequality, translation invariance
and \eqref{eq:quad-mixed-weight} give
\[
 \int\frac{|j_\rho|^s}{p_\rho^{s-1}}
 \le \E|C_\rho|^s\int\frac{|J_h|^s}{k_h^{s-1}}
 \le C_s \varepsilon_0^s K_s(h).
\]
At $s=1$ the first inequality follows directly from the triangle inequality. Integrate the velocity bound using \eqref{eq:transport-speed}. To restore the original density $k_0$ at either endpoint, use the same residual pair $L_\rho$ in both laws and couple the squares by \eqref{eq:quad-taper-cost}. The total distance is at most $C_s(h^{1+1/s}+\varepsilon_0 K_s(h)^{1/s})$. Taking $h=\sqrt{\varepsilon_0}$ for
small $\varepsilon_0>0$ gives an upper bound of order $\varepsilon_0^{(s+1)/(2s)}$ at $s>1$ and
$\varepsilon_0(1+\log(1/\varepsilon_0))$ at $s=1$. At $\varepsilon_0=0$ let $h\downarrow0$.
The restored endpoint at $\rho=0$ is the product of the original marginals.

\begin{proof}[Upper bounds in Theorem~\ref{thm:quadratic-uniform}]
It remains to consider the case where both $\|A\|_{\rm op}$ and $\|B\|_{\rm op}$ exceed $c_s$. It suffices to take $\varepsilon$ smaller than a constant depending on $s$, since independent resampling gives $W_s\le2\|G\|_s\le C_s$. For a unit vector $z$ let $P_z$ denote projection onto $z^\perp$. Choose an eigenvector $u$ of $A$ with unit norm and eigenvalue $a$ satisfying $|a|\ge c_s$. Then $|Bu|\le \varepsilon/|a|$. Set $\widetilde B=P_u B P_u$. For any symmetric $T$ one has $\|T-P_zTP_z\|_{\rm HS}\le2|Tz|$, so $\|B-\widetilde B\|_{\rm HS}\le C_s \varepsilon$. Since $A$ commutes with $P_u$, also $\|A\widetilde B\|_{\rm HS}\le\|AB\|_{\rm HS}$. The operator $\widetilde B$ has an eigenvector $v\perp u$ with unit norm and eigenvalue $b$, $|b|\ge c_s/2$. Consequently $|Av|\le \varepsilon/|b|$, and $\widetilde A=P_v A P_v$ satisfies $\|A-\widetilde A\|_{\rm HS}\le C_s \varepsilon$. Coupling on the same Gaussian vector changes the joint law by at most
$C_s \varepsilon$ in $W_s$, since $\E|q_T(X)|^2=2\|T\|_{\rm HS}^2$ and
$\|q_T(X)\|_s\le C_s\|q_T(X)\|_2$ by hypercontractivity and monotonicity.
Coupling the marginals separately gives the same estimate for the
product law.

With $E=\{u,v\}^\perp$, the new pair has an independent private
square in direction $u$ in its first coordinate and in direction $v$
in its second coordinate, with respective coefficients $a,b$. The
remaining forms have matrices $A_0,B_0$ on $E$. Up to signs and
translations this is the setting above. The products
$\widetilde A\widetilde B$ and $A_0 B_0$ agree on $E$ and vanish on
$E^\perp$. By the Hilbert--Schmidt error bounds,
$\|A_0B_0\|_{\rm HS}+|\tr(A_0B_0)|\le C_s \varepsilon$. For the trace error
use $|\tr(ST)|\le\|S\|_{\rm HS}\|T\|_{\rm HS}$.
The estimate for two private squares gives the asserted bounds (the functions $z^{(s+1)/(2s)}$ and $z[1+\log(1/z)]$ are increasing near zero), since
$\varepsilon\asymp\sqrt\Delta$.

An arbitrary second-chaos pair is represented by two self-adjoint
Hilbert--Schmidt kernels. Project both onto increasing finite-dimensional
Gaussian subspaces and normalise their variances. The resulting variables
converge in $L^2$, hence in every finite $L^k$ by fixed-chaos
hypercontractivity. The joint and product laws converge in $W_s$ and the
defects converge by $L^4$ convergence, so the bounds pass to the limit.
Proposition~\ref{prop:three-gaussians} attains each of these upper rates.
\end{proof}

\paragraph*{Forms in two Gaussian variables}
When $n=2$, a direct coupling gives $W_2\le2\sqrt\Delta$. Indeed, let $u,v$ be orthonormal eigenvectors of $A$, ordered by the absolute eigenvalues $|a_u|\ge |a_v|$. Since $|a_u|\ge1/2$ and $\|B\|_{\rm HS}^2=1/2$, we have $|Bu|\le2\|AB\|_{\rm HS}$ and $a_v^2\le2\|AB\|_{\rm HS}^2$. Replace the $v$-coordinate inside $q_A$ and the $u$-coordinate inside $q_B$ by separate independent Gaussian copies. The resulting two forms are independent. The first replacement costs $4a_v^2$ in mean square, and the second costs $4B_{uu}^2+8B_{uv}^2\le8|Bu|^2$. Thus $W_2^2\le40\|AB\|_{\rm HS}^2\le(5/2)\Delta$ by \eqref{eq:matrix-defect}. The three independent Gaussian variables of Proposition~\ref{prop:three-gaussians} are therefore the minimum needed to attain the $3/8$ obstruction.

\subsection{A power above one quarter at every fixed pair of scalar orders}

\begin{theorem}\label{thm:higher-cutoff}
Let $p,q\ge2$, $m=\min(p,q)$ and $1\le s<\infty$. Put
\[
 \kappa_* = \frac{1}{2s(m-1)},\qquad
 \theta_* = \frac{1}{4-2\kappa_*}.
\]
For every $0<\theta<\theta_*$ and every unit-variance pair of orders $(p,q)$ with $0<\Delta\le1$,
\[
 W_s\le C_{p,q,s,\theta}\Delta^\theta .
\]
In particular $\eta_{p,q}\ge 1/4+1/(32m-36)$, and
$W_2\le C_{p,q}\Delta^{1/4+1/(32m-28)}$.
\end{theorem}

\begin{proof}
Assume $p=m$ and first work in finite dimension. Use the interpolation
of Lemma~\ref{lem:higher-interp}, writing $w=\nabla F(X_\rho)$,
$\Gamma=|w|^2$ and $C_\rho=\langle w,\nabla G(Y)\rangle$ for the
two finite-dimensional polynomials $F,G$. The Gaussian polynomial
$\Gamma$ has degree at most $2m-2$ and $\E\Gamma=m$. Thus the
inequality of Carbery and Wright~\cite[Theorem~8]{CarberyWright01}, in the
Gaussian form of Nourdin and Poly~\cite[Theorem~2.5]{NourdinPoly13}, gives
\[
 \Prob(\Gamma\le z)\le C_m z^\beta,\qquad
 \beta=1/(2m-2),\quad 0<z\le 1.
\]
Fix $b>1$, let $b'=b/(b-1)$ and put $\kappa=\beta/(sb)$.
For $0<\lambda\le1$, we have
\begin{align*}
 \big\|\mathbf1_{\{\Gamma\ge\lambda\}}(1+\Gamma^{-1})\big\|_{sb}
     &\le C_{m,s,b}\,\lambda^{-1+\kappa},\qquad
 \big\|\mathbf1_{\{\Gamma\le 2\lambda\}}\big\|_{sb}
     \le C_{m,s,b}\,\lambda^\kappa .
\end{align*}
Indeed, the contribution of
$2^j\lambda\le \Gamma<2^{j+1}\lambda$ below one to
the $sb$th inverse moment is at most
$C(2^j\lambda)^{\beta-sb}$. The sum is geometric since $sb>\beta$.

Choose a smooth cutoff $0\le\chi\le1$ vanishing on $(-\infty,1]$
and equal to one on $[2,\infty)$. Write $\chi_\lambda=\chi(\Gamma/\lambda)$ and $V=w/\Gamma$ where $w\ne0$, setting $V=0$ where $w=0$. Gaussian divergence in $U$ gives
\[
 |\delta_U(C_\rho\chi_\lambda V)|\le
 C\mathbf1_{\{\Gamma\ge\lambda\}}(1+\Gamma^{-1})
 \left[|C_\rho|\bigl(|\delta_U w|+\|D^2F(X_\rho)\|_{\rm HS}\bigr)
           +|D_U C_\rho|\right].
\]
In fact $|\langle D_U\Gamma,w\rangle|\le2a_\rho\Gamma\|D^2F(X_\rho)\|_{\rm HS}$
and the derivative of the cutoff is supported on
$\lambda\le\Gamma\le2\lambda$. The quantity in brackets has
$L^{sb'}$ norm bounded by $C_{p,q,s,b}\sqrt\Delta$ by
Lemma~\ref{lem:higher-interp} and the derivative moment estimates
in the proof of Proposition~\ref{prop:higher-nondeg}. Hölder's inequality yields
\[
 \|\delta_U(C_\rho\chi_\lambda V)\|_s\le C\sqrt\Delta\,\lambda^{-1+\kappa},
 \qquad \|C_\rho(1-\chi_\lambda)\|_s
                \le C\sqrt\Delta\,\lambda^\kappa .
\]

Let $N$ be an independent standard normal and smooth only the first
coordinate of $Z_\rho$ by adding $(hN,0)$. For a compactly supported
smooth test, differentiate along the interpolation, splitting its
mixed derivative using $1=\chi_\lambda+(1-\chi_\lambda)$. Integrating the first term by
parts in $U$ and the second in $N$, and setting $\rho=\sin\tau$, gives
\[
 \frac{d}{d\tau}\E\phi(Z_\rho+(hN,0))
 =\E\left[\partial_2\phi(Z_\rho+(hN,0))
 \left(\delta_U(C_\rho\chi_\lambda V)+\frac{a_\rho}{h}
 C_\rho(1-\chi_\lambda)N\right)\right].
\]
Conditional expectation given the smoothed pair therefore gives a
velocity in its second coordinate. Its $L^s$ norm is bounded by the
sum of the two preceding estimates, with factor $\|N\|_s/h$ in the
second. Apply \eqref{eq:transport-speed} and remove the smoothing noise at each endpoint at cost $h\|N\|_s$. This gives
\[
 W_s\le C\left(h+\sqrt\Delta\,\lambda^{-1+\kappa}
                   +\sqrt\Delta\,\lambda^\kappa/h\right).
\]
Set $h=\lambda=\Delta^{1/(4-2\kappa)}$ and let $b\downarrow1$.
This proves every stated strict power, with a constant allowed to
depend on it. Finite-dimensional projections of the two kernels,
normalised to unit variance, converge in every finite $L^k$ by
fixed-chaos hypercontractivity. Thus their joint and product laws
converge in $W_s$ and their square covariances converge. All bounds
are independent of dimension and pass to the limit. For $\Delta$ bounded away from zero, resampling $G$ gives a uniform constant.
At $s=2$, $\theta_*=(2m-2)/(8m-9)=1/4+1/(32m-36)$.
The exponent $1/4+1/(32m-28)$ is strictly smaller, so the estimate
holds at that power itself.
\end{proof}

\subsection{One quadratic coordinate}
\begin{theorem}[One quadratic coordinate]\label{thm:one-quadratic}
Let $F=I_2(f)$ and $G=I_q(g)$ be standardised scalar multiple integrals,
$q\ge1$. For $1\le s<\infty$ and $0\le\Delta\le1$,
\[
 W_s\bigl(\Law(F,G),\Law(F)\otimes\Law(G)\bigr)
   \le C_{q,s}\,\Delta^{(2s+1)/(8s)} .
\]
In particular $W_2\le C_q\Delta^{5/16}$.
\end{theorem}

\begin{proof}
Work first in a finite Gaussian space and write $F=q_A(X)$ with
$2\|A\|_{\rm HS}^2=1$. If $\|A\|_{\rm op}\le c_s$, the Laplace
estimate in the proof of Theorem~\ref{thm:quadratic-uniform} gives a
uniform bound on $\E|2AX|^{-8s}$. Proposition~\ref{prop:higher-nondeg}
then gives $W_s\le C_{q,s}\sqrt\Delta$.

Otherwise take a unit eigenvector $u$ with eigenvalue $a$ satisfying
$|a|\ge c_s$ and decompose $A=a\,u\otimes u+A_0$, $A_0u=0$.
Reflecting $F$ if necessary, take $a>0$. Put $g_u=g(u,\cdot)$.
In an eigenbasis of $A$ with eigenvalues $a_j$ one has
$\|f\otimes_1g\|^2=\sum_j a_j^2\|g(e_j,\cdot)\|^2$.
The contraction bound of Nourdin and Rosiński~\cite[(3.6)]{NR} therefore gives
$|a|\|g_u\|\le C_q\sqrt\Delta$.
Replace $X_u$ inside $G$ by an independent standard normal $X'_u$,
writing $G'$ for the result. Conditional Gaussian Poincaré gives
$\|G-G'\|_2^2\le2\E|D_uG|^2=2q\,q!\,\|g_u\|^2$.
Since $G-G'$ lies in chaos $q$ of the enlarged space,
$\|G-G'\|_s\le C_{q,s}\sqrt\Delta$ for every finite $s$.

The square $aX_u^2$ is now independent of the residual pair
$(q_{A_0},G')$. Relabel $X'_u$ as the $u$th coordinate of the residual Gaussian input. The kernels of
the residual pair are then $A_0$ and $g$. Their first contraction
is $f\otimes_1g-a\,u\otimes g_u$.
If $q\ge2$, their second contraction is
$f\otimes_2g-a\,g(u,u,\cdot)$, where $\|g(u,u,\cdot)\|\le\|g_u\|$.
Thus every residual contraction is $O_q(\sqrt\Delta)$ by the same
covariance identity. Lemma~\ref{lem:higher-interp}, in its contraction
form, gives $\sup_\rho\|C_\rho\|_s\le C_{q,s}\sqrt\Delta$ for the
interpolation $L_\rho=(q_{A_0}(X_\rho),G'(Y))$ of these residual inputs.

A common translation removes the centring constant of the private
square. Its density is $k_0(x)=(2\pi a x)^{-1/2}e^{-x/(2a)}$ on $x>0$.
For $0<h\le1/2$ replace it by the density $k_h=k_0 b_h$, where
\[
 b_h(x)=\min\{1,(x/h)^{s+1}\}+c_h\psi(x/h).
\]
Here $\psi\ge0$ is smooth, supported in $(1,2)$ and has positive
integral. Choose $c_h$ so that $\int k_h=1$. Both the removed mass and
$\int k_0(x)\psi(x/h)\,dx$ are comparable to $\sqrt h$, uniformly in
$a\in[c_s,1]$. Thus $c_h$ is uniformly bounded, and coupling the
common mass identically and the remaining mass in $[0,2h]$ gives
$W_s(k_0,k_h)^s\le C_sh^{s+1/2}$. The zero extension of $k_h$ has no
boundary atom in its derivative since $k_h(0+)=0$. Write
$\ell_h=k_h'/k_h$ on $(0,\infty)$. Almost everywhere
$|\ell_h(x)|\le C_s(1+x^{-1})$. Integration on $(0,h)$, $(h,1)$ and
$(1,\infty)$ gives
\[
 \int |\ell_h|^sk_h\,dx\le C_s h^{1/2-s}.
\]

Let $T_h$ have density $k_h$ independently of the residual inputs and put
$Z_\rho=L_\rho+(T_h,0)$. Gaussian interpolation followed by integration
by parts in $T_h$ gives
\[
 \frac{d}{d\rho}\E\phi(Z_\rho)
   =-\E[C_\rho\ell_h(T_h)\,\partial_2\phi(Z_\rho)].
\]
The conditional expectation of $-C_\rho\ell_h(T_h)$ given $Z_\rho$ is
therefore a velocity in the second coordinate. Independence bounds
its $L^s$ norm by $C_{q,s}\sqrt\Delta\,h^{1/(2s)-1}$ uniformly in
$\rho$. Integrating in $\rho$ by \eqref{eq:transport-speed} bounds the distance between the regularised endpoints. Restore the private square at both endpoints
and include the resampling cost at the joint endpoint. At $\rho=0$
the restored law is the product of the original marginals. Thus
\[
 W_s\le C_{q,s}\bigl(\sqrt\Delta+h^{1+1/(2s)}
                     +\sqrt\Delta\,h^{1/(2s)-1}\bigr).
\]
For $0<\Delta\le1/16$, take $h=\Delta^{1/4}$. At $\Delta=0$ use
independence, and for $1/16<\Delta\le1$ use the uniform fixed-chaos
moment bound. Finally approximate both kernels on common finite
Gaussian subspaces and normalise. The integrals converge in every
finite $L^r$ by hypercontractivity, so the joint and product laws
converge in $W_s$ and the defects converge. This proves the same
estimate on the full Wiener space.
\end{proof}

\begin{corollary}\label{cor:one-quadratic-refined}
For $q\ge3$ one has
\[
 \eta_{2,q}\ge\frac{10(q-1)}{32q-35}
        =\frac5{16}+\frac{15}{16(32q-35)} .
\]
\end{corollary}
\begin{proof}
The same isolated square can be combined with the gradient cutoff of
Theorem~\ref{thm:higher-cutoff}. More generally put $c=1/(2s)$,
$\kappa_*=1/(2s(q-1))$ for $1\le s<\infty$. Keep $k_h$ and $T_h$ from
the one-square proof. Evaluate $q_{A_0}$ at $Y$ and $G'$ at
$X_\rho=\rho Y+a_\rho U$, reversing the roles of the two residual
Gaussian inputs. Write $w=(DG')(X_\rho)$, $\Gamma=|w|^2$ and let
$C_\rho$ be the resulting coefficient. The contraction estimate above
also bounds $D_U C_\rho$ by $C_{q,k}\sqrt\Delta$ in every fixed $L^k$, $k\ge2$.
As in the cutoff proof, put $\chi_\lambda=\chi(\Gamma/\lambda)$ and split the derivative in Lemma~\ref{lem:higher-interp} using $1=\chi_\lambda+(1-\chi_\lambda)$. Put $\rho=\sin\tau$.
Integrating the first part by parts in $U$ yields an $x$-velocity with
unconditioned value $\delta_U(C_\rho\chi_\lambda w/\Gamma)$.
The estimates in Theorem~\ref{thm:higher-cutoff}, applied to the
unit-variance $G'$ of order $q$, bound its $L^s$ norm by
$C\sqrt\Delta\,\lambda^{-1+\kappa}$ for each $0<\kappa<\kappa_*$.
Integrating the second part by parts in $T_h$ yields a $y$-velocity
$-a_\rho C_\rho(1-\chi_\lambda)\ell_h(T_h)$ before conditioning.
By independence its norm is at most
$C\sqrt\Delta\,\lambda^\kappa h^{c-1}$. Thus the total distance,
including restoration of the private square and the resampling cost,
is bounded, for small $\Delta>0$, by
\[
 C\bigl(h^{1+c}+\sqrt\Delta\,\lambda^{-1+\kappa}
     +\sqrt\Delta\,\lambda^\kappa h^{c-1}+\sqrt\Delta\bigr).
\]
Set $\lambda=h^{1-c}$ and
$h=\Delta^{1/[4-2\kappa(1-c)]}$. This proves every exponent
strictly below $(1+c)/[4-2\kappa_*(1-c)]$. At $s=2$, taking the
supremum gives the assertion.
\end{proof}

\section{Sharpness and obstructions by chaos order}\label{sec:orders}
\subsection{One first-chaos coordinate}
Let $F=\mathbb W(h)$ with $\|h\|_{\mathfrak H}=1$ and write $D_hG=\langle DG,h\rangle_{\mathfrak H}$ componentwise. The space $\mathbb D^{1,s}$ is the closure of smooth cylindrical functionals in the first-order Gaussian Sobolev norm. Nachit and Tudor~\cite[Theorem~1]{NachitTudor} characterise independence from $F$ by $D_hG=0$ for scalar finite sums of chaoses. Resampling the Gaussian direction $h$ gives the following quantitative bound for vector-valued $G$.

\begin{proposition}\label{prop:first}
Let $1\le s<\infty$ and $G\in\mathbb D^{1,s}(\R^k)$ on the Gaussian space. Write $P=\Law(F,G)$ and $Q=\Law(F)\otimes\Law(G)$. For a standard normal $N$,
\[
 W_s(P,Q)\le \frac{\pi}{2}\|N\|_s\,\|D_hG\|_s,
 \qquad W_2(P,Q)\le\sqrt2\,\|D_hG\|_2\quad(G\in\mathbb D^{1,2}).
\]
If $G$ is scalar in homogeneous chaos $q\ge1$, then
\[
 W_s(P,Q)\le\max\{1,(s-1)^{q/2}\}\sqrt{\Cov(F^2,G^2)} .
\]
\end{proposition}
\begin{proof}
Write $G=g(F,V)$, with $V$ the independent Gaussian complement, and set $G'=g(F',V)$ for an independent standard normal $F'$. The pair $(F,G')$ has law $Q$, so $W_s(P,Q)\le\|G-G'\|_s$. For smooth cylindrical $g$, apply the Gaussian rotation argument of Maurey and Pisier as presented by Pisier~\cite[Theorem~2.2]{Pisier} to $F_\theta=F\cos\theta+F'\sin\theta$. Its derivative $\dot F_\theta$ is standard normal and independent of $(F_\theta,V)$. Integrating $\partial_1g(F_\theta,V)\dot F_\theta$ from $0$ to $\pi/2$ and using Minkowski gives the first bound. At $s=1$ the constant is $(\pi/2)\E|N|=\sqrt{\pi/2}$. Approximation by smooth cylindrical functions in $\mathbb D^{1,s}$ extends it to the stated domain, including $s=1$. At $s=2$ the conditional Gaussian Poincaré inequality gives
\[
 \E|G-G'|^2=2\E|G-\E[G\mid V]|^2\le2\E|D_hG|^2 .
\]

For a scalar $G$ in chaos $q$, write $G=\sum_{k=0}^q H_k(F)A_k$, where $A_k$ lies in chaos $q-k$ of the complement. Orthogonality and the Hermite recurrence give
\[
 \E|D_hG|^2=\sum_{k=1}^q k\, k!\,\E A_k^2=\tfrac12\Cov(F^2,G^2).
\]
The quadratic coupling thus proves the bound for $1\le s\le2$. For $s>2$, $G-G'$ lies in chaos $q$ of the enlarged Gaussian space, so Gaussian hypercontractivity (see Nualart~\cite{Nualart} or Nourdin and Peccati~\cite{NourdinPeccati12}) gives $\|G-G'\|_s\le(s-1)^{q/2}\|G-G'\|_2$.
\end{proof}

\paragraph*{Sharpness with a first-chaos coordinate}
Let $F$ be standard Gaussian and let $A_0$ be a unit-variance element of chaos $q\ge1$ on its independent Gaussian complement. For $q!t^2<1$ put
\[
 G_t=(1-q!t^2)^{1/2}A_0+tH_q(F).
\]
This is a unit-variance element of chaos $q$, and the identity in Proposition~\ref{prop:first} gives $\Delta_t=2q\,q!t^2$.
Choose a smooth, nonnegative, compactly supported $\chi$ with $\E[\chi(F)H_q(F)^2]>0$, and set $v=\chi H_q$ and $\psi=\arctan$. The product $(x,y)\mapsto v(x)\psi(y)$ is bounded and Lipschitz. Since $\psi'$ and $\psi''$ are bounded, expansion in $t$ gives
\[
 \Cov(v(F),\psi(G_t))
 = t\,\E[\chi(F)H_q(F)^2]\,\E[\psi'(A_0)]+O(t^2).
\]
Both factors are positive. Lipschitz duality gives $W_1\gtrsim|t|$, and Proposition~\ref{prop:first} supplies the matching $W_s\lesssim_{q,s}|t|$. Thus the square-root power is optimal for every pair $(1,q)$.

\subsection{A shared perturbation of two local minima}
When both orders are at least two, the square-root bound already fails for $W_1$. A common second-chaos multiplier moves a critical value of each Hermite polynomial in the same direction, even when their orders differ.
\begin{proposition}\label{prop:moving}
For each fixed $p,q\ge2$, there are centred, unit-variance scalar variables $F_t,G_t$
of respective chaos orders $p,q$ with $\Delta_t=\Cov(F_t^2,G_t^2)\asymp_{p,q}t^4$ and
\[
  W_1(P_t,Q_t)\ \ge\ c_{p,q}t^2\log(1/t)
\]
for all sufficiently small $t>0$, where $P_t=\Law(F_t,G_t)$ and
$Q_t=\Law(F_t)\otimes\Law(G_t)$.

\end{proposition}

\begin{proof}
Let $X,Y,U$ be independent standard Gaussians and put $S=H_2(U)$.
Before normalisation, take
\[
 A_t=H_p(X)+tS H_{p-2}(X),\qquad
 B_t=H_q(Y)+tS H_{q-2}(Y).
\]
Each product belongs to the asserted homogeneous chaos by independence.
Given $S$, the two coordinates are independent and
\[
 \E[A_t^2\mid S]=p!+t^2 S^2(p-2)!.
\]
The corresponding formula holds for $B_t$. Thus their unnormalised
defect is $56(p-2)!(q-2)!t^4$.
Their variances are $d!+2(d-2)!t^2$ for $d=p,q$.

Fix $d\ge2$, set $P=H_d$, $D=H_{d-2}$, and choose a local minimum
value $c=c_d$ of $P$. The critical points of $P$ are simple roots of
$dH_{d-1}$, and at such a point $z$ the Hermite differential equation
and recurrence give
\[
  P''(z)=-dP(z),\qquad D(z)=-P(z)/(d-1).
\]
It follows that $c<0$ and all the critical points at level $c$ are
minima with $D(z)>0$. Regular preimages can occur at this level.
For $L_d(r,\xi)=\Prob(P(X)+\xi D(X)\le c+r)$, we claim that there
exist $b,\eta,r_*>0$ depending only on $d$ such that
\begin{equation}\label{eq:moving-fold-cdf}
 \partial_\xi L_d(r,\xi)\le-b/\sqrt r
 \qquad(0<r\le r_*,\ |\xi|\le\eta r).
\end{equation}
To see this, take disjoint neighbourhoods of the preimages of $c$.
Near each minimum, $P+\xi D$ has a unique minimum $z(\xi)$ with value
$c+O(|\xi|)$, with second derivative bounded above and below by positive
constants. Choose $\eta$ so the level $c+r$ lies between $r/2$
and $3r/2$ above this minimum. At the two preimages, the derivative of $P+\xi D$ has magnitude comparable to $\sqrt r$, and $D$ stays
uniformly positive. Near regular preimages the derivatives stay bounded
away from zero. These inverse branches exhaust the roots for small
$r,\xi$, since the leading coefficient is fixed and all roots in a
bounded level set lie in a common compact interval. Differentiating the
Gaussian masses of the intervening intervals gives, with $\varphi$ the
standard Gaussian density,
\[
 \partial_\xi L_d(r,\xi)
 =-\sum_{x\, :\, P(x)+\xi D(x)=c+r}
  \frac{D(x)\varphi(x)}{|P'(x)+\xi D'(x)|}.
\]
Each minimum contributes a negative quantity of order $r^{-1/2}$, and
regular inverse branches contribute $O(1)$. This proves \eqref{eq:moving-fold-cdf}.

Let $S'$ be an independent copy of $S$. The difference of the
joint and product probabilities of the quadrant
$(-\infty,c_p+r]\times(-\infty,c_q+r]$ for the unnormalised coordinates is
\[
 D_t(r)=\tfrac12\E\left[
    (L_p(r,tS)-L_p(r,tS'))(L_q(r,tS)-L_q(r,tS'))\right].
\]
On $\max(|tS|,|tS'|)\le\eta r$, the product is at least
$c t^2(S-S')^2/r$, by \eqref{eq:moving-fold-cdf}, with $\eta$ chosen for both orders.
For $\sqrt t\le r\le r_*$, the complementary probability is
at most $C\exp(-c/\sqrt t)$ by the Gaussian square tail. The
expectation of $(S-S')^2$ on the central event is bounded below
uniformly, for example by restriction to a fixed bounded set of
positive probability on which $|S-S'|$ is separated from zero.
As each CDF difference is bounded by one, it follows that
$D_t(r)\ge c't^2/r$ on this range. Finally,
\[
 h_t(a,b)=\int_{\sqrt t}^{r_*}
     \mathbf 1_{\{a\le c_p+r,\ b\le c_q+r\}}\,dr
 =\big(r_*-\max\{\sqrt t,a-c_p,b-c_q\}\big)_+
\]
is $1$-Lipschitz for the Euclidean metric. Its expectation difference
is $\int_{\sqrt t}^{r_*}D_t(r)\,dr$, giving the lower bound before normalisation. Dividing by the two standard deviations preserves it up to a constant, since both standard deviations are bounded above and below uniformly for small $t$.
\end{proof}
\begin{corollary}[Square-root dichotomy]\label{thm:dichotomy}
Fix positive chaos orders $p,q$ and $1\le s<\infty$. There is a finite $C_{p,q,s}$ such that every scalar unit-variance pair of these orders satisfies
\begin{equation}\label{eq:question}
 W_s\big(\Law(F,G),\Law(F)\otimes\Law(G)\big)\le C_{p,q,s}\sqrt{\Cov(F^2,G^2)}
\end{equation}
if and only if $\min(p,q)=1$. In the positive case one can take $C_{p,q,s}=\max\{1,(s-1)^{\max(p,q)/2}\}$. In the negative case there are pairs with $\Delta\downarrow0$ and $W_1/\sqrt\Delta\gtrsim_{p,q}\log(1/\Delta)$.
\end{corollary}

\begin{proof}
By symmetry Proposition~\ref{prop:first} proves \eqref{eq:question} whenever $\min(p,q)=1$, with the stated constant. If $p,q\ge2$, Proposition~\ref{prop:moving} gives unit-variance pairs with $\sqrt{\Delta_t}\asymp t^2$ and $W_s\ge W_1\gtrsim t^2\log(1/t)$. Dividing yields the claimed logarithmic divergence, since $\log(1/\Delta_t)=4\log(1/t)+O(1)$.
\end{proof}

\subsection{Harmonic polynomials}

\begin{proposition}\label{prop:harmonic}
Let $n\ge5$, let $T_n=\operatorname{Re}\big((X+iY)^n\big)$ for independent standard
Gaussians $X,Y$, and let $A,B,S$ be independent copies of $T_n$. Write
$P_t=\Law(A+tS,B+tS)$ and let $Q_t$ be the product of its marginals. For every $1\le s<\infty$,
\[
 W_s(P_t,Q_t)^s\gtrsim_{n,s}t^{s+4/n}\qquad(t\downarrow0).
\]
Both standardised coordinates belong to chaos $n$, and any uniform
$W_2\le C_n\Delta^{\eta}$ on such pairs requires
$\eta\le1/4+1/(2n)$.
\end{proposition}

\begin{proof}
The homogeneous harmonic polynomial $\operatorname{Re}((x+iy)^n)$ is an
eigenfunction of the Gaussian Ornstein--Uhlenbeck generator with
eigenvalue $-n$, so $T_n$ belongs to the $n$th chaos. This is also the real part of the purely holomorphic degree-$n$ polynomial in the complex Wiener chaos of Itô~\cite{Ito52}. Write $T_n=R^n V$,
where $R$ has Rayleigh density and $V=\cos(n\Theta)$ for an independent
uniform angle $\Theta$. With $\beta=2/n$, the density on either side of
zero is
\[
 f(x)=|x|^{\beta-1} L(|x|^\beta),\qquad
 L(z)=\frac1n\E\!\left[\mathbf1_{\{V>0\}}|V|^{-\beta}
                         e^{-z|V|^{-\beta}/2}\right].
\]
The arcsine density of $V$ gives $0<L(0)<\infty$, and dominated
convergence gives $L(z)\to L(0)$ as $z\downarrow0$. Since
$0\le L(z)\le L(0)$ for $z\ge0$, every interval of length $h$
has probability at most $C_n h^\beta$.

For $b>0$ put
$K_b(v)=\int_{-b-v}^{b-v}|z|^{\beta-1}\,dz$. Conditional on $S=v$,
the probability that $A+tS\in[-bt,bt]$, divided by $t^\beta$,
converges to $L(0)K_b(v)$ and is uniformly bounded in $v$ for fixed $b$.
Thus, for $D_t=[-t,t]^2$,
\[
 t^{-2\beta}(P_t-Q_t)(D_t)\longrightarrow L(0)^2\Var(K_1(S))>0.
\]
Indeed $K_1$ decreases strictly in $|v|$. By continuity in $b$, this
excess is still at least $ct^{2\beta}$ when the target box is enlarged
to $(1+\alpha)D_t$ for some fixed $\alpha>0$. Every coupling moves
this much mass by at least $\alpha t$. The unnormalised defect is $t^4\Var(S^2)>0$ by conditional independence. Division of both
coordinates by $\sqrt{(1+t^2)\Var(T_n)}$ preserves the transport lower bound up to a constant
and gives $\Delta\asymp_n t^4$, proving the exponent bound.
\end{proof}
\begin{corollary}\label{cor:mixed-ceiling}
For $p,q\ge2$, let $a_d=\min(1/2,2/d)$ and
$\gamma=a_p+a_q$. There are standardised scalar pairs of
orders $(p,q)$ with $\Delta_t=2t^4/(1+t^2)^2$ whose joint law $P_t$ and product of marginals $Q_t$ satisfy
\[
 W_s(P_t,Q_t)^s\gtrsim_{p,q,s} t^{s+\gamma},
 \qquad 1\le s<\infty .
\]
In particular a uniform $W_2\le C_{p,q}\Delta^\eta$ at these orders
requires $\eta\le1/4+\gamma/8$. If $\max(p,q)>4$, then
$W_1/\sqrt{\Delta_t}\gtrsim t^{\gamma-1}\to\infty$.
\end{corollary}

\begin{proof}
Use independent centred, variance-one private variables $V_p,V_q'$.
In degree $d\le4$, take a standardised $H_d(X)$ and let $c_d$ be a
negative local minimum value after scaling. In degree $d\ge5$, use the
standardised harmonic variable of Proposition~\ref{prop:harmonic}
and take $c_d=0$. Let $M_{p-1},M'_{q-1}$ be independent products of
$p-1,q-1$ standard Gaussians, independent of the private variables
and of a further standard Gaussian $U$. Before final standardisation set
\[
 A_t=V_p+tU M_{p-1},\qquad B_t=V_q'+tU M'_{q-1}.
\]
Each variable is in its stated chaos. Given $|U|$, the coordinates
are independent by symmetry and both conditional second moments equal
$1+t^2U^2$. Division by $\sqrt{1+t^2}$ gives the stated defect.

For the Hermite private variables we need two local facts. Write
$T=H_d/\sqrt{d!}$ and let $N$ be standard normal. Since $H_d'=dH_{d-1}$
has simple roots, $T$ has finitely many nondegenerate critical points.
On either inverse branch near a critical point $z$, the Gaussian density
after the change of variables is at most $C_d|y-T(z)|^{-1/2}$.
Away from these neighbourhoods $|T'|$ is bounded below, including in
the tails. Integrating over the finitely many branches gives
\[
 \sup_{v\in\R}\Prob\{T(N)\in[v,v+r]\}\le C_d\sqrt r
 \qquad(0<r\le1).
\]
At the chosen negative critical value $c_d$, all critical preimages are
minima since $T''(z)=-d c_d>0$ there. For each fixed bounded interval $I$,
a quadratic expansion at these minima gives
\[
 \lim_{t\downarrow0}t^{-1/2}\Prob\{T(N)\in c_d+t I\}
    =k_d\int_{I\cap(0,\infty)} x^{-1/2}\,dx,\qquad k_d>0.
\]
Indeed, each of the two branches near a minimum contributes a positive
multiple of the displayed integral after rescaling, and the regular
preimages contribute $O(t)$.

For either coordinate before final standardisation, condition on $|U|=u$.
The probability of $[c_d-bt,c_d+bt]$, divided by $t^{a_d}$,
converges for $b>0$ to
\[
 G_d(b,u)=C_d\,\E\!\int_{-b-u|M_{d-1}|}^{b-u|M_{d-1}|}
                    |x|^{a_d-1}\,dx,\qquad C_d>0.
\]
Indeed the Hermite local limit at $c_d$ has profile
$\mathbf1_{\{x>0\}}x^{-1/2}$ up to a constant. For a symmetric window,
averaging over the sign of $M_{d-1}$ replaces this profile by
$|x|^{-1/2}/2$. The harmonic local limit already has the two-sided
profile $|x|^{a_d-1}$. The interval bounds give a dominating constant $C b^{a_d}$ for all translations of the window. For each fixed $b$, $G_d(b,u)$ strictly decreases on $u\ge0$:
translating the symmetric interval away from zero strictly decreases
the integral, and $|M_{d-1}|>0$ almost surely. To see that the covariance of the two limits is strictly positive, write $V=|U|$, let $V'$ be an independent copy, and set $g_d(u)=G_d(b,u)$. Then
\[
 2\Cov(g_p(V),g_q(V))
   =\E[(g_p(V)-g_p(V'))(g_q(V)-g_q(V'))]>0,
\]
since the factors have the same strict sign whenever $V\ne V'$.
The covariance is the limit of the joint mass minus the product mass of the two windows
divided by $t^\gamma$. The product coefficient is continuous in $b$,
so enlarging each target window by $\alpha t$ at both ends preserves
an excess of at least $ct^\gamma$ for some fixed $\alpha>0$.
This mass must travel at least $\alpha t$, proving the lower bound.
\end{proof}

\begin{proof}[Proof of Theorem~\ref{thm:classification}]
For $\min(p,q)=1$, Proposition~\ref{prop:first} gives the quadratic bound with constant one, and the first-chaos example in this section rules out every larger exponent. Theorem~\ref{thm:quadratic-uniform} gives the value at $(2,2)$. When $p=2$ and $q\ge3$, Theorem~\ref{thm:one-quadratic} gives the uniform bound at power $5/16$, and Corollary~\ref{cor:one-quadratic-refined} improves the lower bound on $\eta_{2,q}$ at each fixed $q$. Corollary~\ref{cor:mixed-ceiling} gives the upper bound $5/16+a_q/8$, so $\eta_{2,q}\to5/16$. For $p,q\ge3$, the lower and upper bounds follow respectively from Theorem~\ref{thm:higher-cutoff} and Corollary~\ref{cor:mixed-ceiling}.
Finally, $a_p+a_q\le 2/p+2/q\le4/\min(p,q)$, so the scalar upper bounds converge to $1/4$ whenever $\min(p,q)\to\infty$.
\end{proof}

\paragraph*{The remaining scalar exponents}
For $p,q\ge2$ with $\max(p,q)\ge3$, the interval in Theorem~\ref{thm:classification} leaves open the value of $\eta_{p,q}$. How sharply can a unit-variance element of a fixed chaos concentrate near a point? Let $b_d$ be the supremum of $b>0$ for which $\sup_z\Prob(|F-z|\le r)\le C_{d,b}r^b$ for all unit-variance $F$ in chaos $d$ and $0<r\le1$. The inequality of Carbery and Wright~\cite[Theorem~8]{CarberyWright01}, in the Gaussian form of Nourdin and Poly~\cite[Theorem~2.5]{NourdinPoly13}, gives $b_d\ge1/d$. Indeed, apply it to a finite Gaussian polynomial $F-z$, using $\|F-z\|_2\ge1$, and approximate a general chaos element in $L^2$, enlarging the interval before passing to the limit. The example $x^d$ of Nourdin and Poly~\cite{NourdinPoly13} has lower chaos components for $d\ge2$. Our Hermite minima and harmonic examples give $b_d\le a_d$. In particular $b_2=1/2$. At this endpoint the inequality holds with a constant uniform over the second chaos, and a single Gaussian square attains the power. Together with Theorem~\ref{thm:quadratic-uniform}, this gives $\eta_{2,2}=1/4+(b_2+b_2)/8$.

In the proofs of Theorems~\ref{thm:quadratic-uniform} and~\ref{thm:one-quadratic}, regularising the independent squares at scale $h$ costs $O(h^{2+\beta})$ in squared transport, and interpolation costs $O(\Delta h^{\beta-2})$. Here $\beta=1$ for two squares and $\beta=1/2$ for one. Balancing the bounds at $h=\Delta^{1/4}$ gives the power $1/4+\beta/8$ in $W_2$. Corollary~\ref{cor:mixed-ceiling} gives an obstruction of the same form with $\beta=a_p+a_q$.

The first open case is $(2,3)$. Corollaries~\ref{cor:one-quadratic-refined} and~\ref{cor:mixed-ceiling} give $20/61\le\eta_{2,3}\le3/8$. Using the small-interval exponents of both coordinates would predict $\eta_{2,3}=5/16+b_3/8$.

\emph{Question.} Does $\eta_{p,q}=1/4+(b_p+b_q)/8$ hold for every $p,q\ge2$?

\section*{Acknowledgments}
The author acknowledges Czech Science Foundation (GAČR) grant 27-28134S.

\section*{Statement on AI use}
ChatGPT (OpenAI) Astra 6.2 assisted with proof checking, literature searches, and editing the final version of the manuscript. Claude (Anthropic) Fable 5.2 reviewed the higher-order interpolation arguments and assisted with proof checking. The author takes responsibility for the manuscript.

\end{document}